\documentclass[12pt]{amsart}
\usepackage{amsmath,amssymb,amsthm,mathtools}
\usepackage[margin=1in]{geometry}
\usepackage{microtype}
\usepackage[hidelinks]{hyperref}

\AtBeginDocument{\begingroup\Tiny\endgroup}

\newtheorem{theorem}{Theorem}[section]
\newtheorem{proposition}[theorem]{Proposition}
\newtheorem{lemma}[theorem]{Lemma}
\newtheorem{corollary}[theorem]{Corollary}
\theoremstyle{remark}
\newtheorem{remark}[theorem]{Remark}

\newcommand{\R}{\mathbb{R}}
\newcommand{\E}{\mathbb{E}}

\hypersetup{
  pdftitle={Exact asymptotics for covering functionals of finite-dimensional ell-p balls},
  pdfauthor={Feifei Chen, Yanlu Lian, Senlin Wu, and Fei Xue}
}

\title[Covering functionals of finite-dimensional $\ell_p$ balls]{Exact
  asymptotics for covering functionals of finite-dimensional $\ell_p$ balls}

\author{Feifei Chen}
\address{School of Mathematics, North University of China, Taiyuan 030051, China}
\email{chernfeifei@163.com}

\author{Yanlu Lian}
\address{School of Mathematics, Hangzhou Normal University, Hangzhou 311121, China}
\email{yllian@hznu.edu.cn}

\author{Senlin Wu}
\address{School of Mathematics, North University of China, Taiyuan 030051, China}
\email{wusenlin@nuc.edu.cn}

\author{Fei Xue}
\address{School of Mathematical Sciences, Nanjing Normal University, Nanjing 210046, China}
\email{05429@njnu.edu.cn}
\date{}


\begin{document}

\begin{abstract}
Let $K$ be a convex body in $\R^n$ and let $m$ be a positive integer.
For $\gamma>0$ denote by $N(K,\gamma K)$ the least number of translates of $\gamma K$
covering $K$.
Put $\Gamma_m(K)=\inf\left\{\gamma>0\;\middle\vert\;N(K,\gamma K)\le m\right\}$.
Let $B_p^n$ be the unit ball of $\ell_p^n$.
For fixed $1\le p<\infty$ and $0<\gamma<1$ we prove that
\begin{displaymath}
  \lim_{n\to\infty}\frac1n\log N(B_p^n,\gamma B_p^n)=C_p(\gamma^p),
\end{displaymath}
where $C_p(D)=\sup_{\E|X|^p\le1}R_{X,p}(D)$ and $R_{X,p}$ denotes the rate--distortion
function of a real random variable $X$ for the distortion $|x-y|^p$.
If $n^{-1}\log m_n\to R>0$, then $\Gamma_{m_n}(B_p^n)\to D_p(R)^{1/p}$, where $D_p(R)$ is
the unique solution of $C_p(D)=R$.
We deduce the corresponding limit for the dyadic entropy numbers of the identity on
$\ell_p^n$.
For fixed $1\le p\le\infty$, the limit of $\Gamma_{2^n}(B_p^n)$ is $1/2$ if and only if
$p\in\{1,2,\infty\}$.
For all other $p$ the limit is strictly larger than $1/2$.
For the lower estimate we use independent copies of a real random variable.
For the upper estimate we use random translates to cover each class of quantized vectors
with a given empirical distribution.
To prove strictness we use zeros of Fourier transforms to exclude certain convolution
factorizations of generalized Gaussian laws.
\end{abstract}

\maketitle

\section{Introduction and main results}

All normed spaces considered in this paper are real, and all balls are closed.
We write $\mathbb{N}=\{1,2,\ldots\}$ and use natural logarithms.
For $n\in\mathbb{N}$ a convex body in $\R^n$ is a compact convex set with nonempty interior.
For such a body $K$ and $\gamma>0$ put
\begin{displaymath}
  N(K,\gamma K):=\min\left\{m\in\mathbb{N}\;\middle\vert\;
    K\subseteq\bigcup_{j=1}^m(c_j+\gamma K)
    \text{ for some }c_1,\ldots,c_m\in\R^n\right\}.
\end{displaymath}
For $m\in\mathbb{N}$ the covering functional is defined by
\begin{displaymath}
  \Gamma_m(K):=\inf\left\{\gamma>0\;\middle\vert\;N(K,\gamma K)\le m\right\}.
\end{displaymath}
Comparison of volumes gives
\begin{equation}\label{eq:volume-intro}
  N(K,\gamma K)\ge\gamma^{-n}
  \quad\text{and}\quad
  \Gamma_m(K)\ge m^{-1/n}.
\end{equation}
In this notation Hadwiger's covering problem asks whether $\Gamma_{2^n}(K)<1$ for every
convex body $K$ in $\R^n$.
For the geometric, analytic, and algorithmic aspects of the problem, see
Zong~\cite{Zong2010} and He--Martini--Wu~\cite{HMW2016}.

For $1\le p<\infty$, put $\|x\|_p:=(\sum_{i=1}^n|x_i|^p)^{1/p}$ and
$B_p^n:=\left\{x\in\R^n\;\middle\vert\;\|x\|_p\le1\right\}$.
For $p=\infty$, put $B_\infty^n:=[-1,1]^n$.
For bounds on $\Gamma_{2^n}(B_p^n)$ independent of $n$, see~\cite{CGLW2025,CHW2026}.
By \eqref{eq:volume-intro}, $\Gamma_{2^n}(B_p^n)\ge1/2$.
For which $p$ does $\Gamma_{2^n}(B_p^n)$ tend to $1/2$ as $n\to\infty$?

For finite $p$ we consider the more general problem of determining the limit of
$\Gamma_{m_n}(B_p^n)$ when $n^{-1}\log m_n\to R>0$.
To this end we first determine the exponential growth rate of $N(B_p^n,\gamma B_p^n)$ for
fixed $0<\gamma<1$.

Let $P$ and $Q$ be probability measures on the same measurable space.
Their relative entropy is
$D_{\mathrm{KL}}(P\|Q)=\int\log(\mathrm{d}P/\mathrm{d}Q)\,\mathrm{d}P$ if $P\ll Q$ and
$+\infty$ otherwise.
For random variables $U$ and $V$ denote their laws by $P_U$ and $P_V$, respectively, and
their joint law by $P_{U,V}$.
The mutual information of $U$ and $V$ is $I(U;V):=D_{\mathrm{KL}}(P_{U,V}\|P_U\otimes P_V)$.

Fix $1\le p<\infty$.
For a real random variable $X$ and $D\ge0$ put
\begin{displaymath}
  R_{X,p}(D):=\inf\left\{I(X;Y)\;\middle\vert\;\E|X-Y|^p\le D\right\}.
\end{displaymath}
Here the infimum is taken over all joint laws of $(X,Y)$ with first marginal $P_X$ and
real-valued $Y$.
We call $Y$ a reproduction of $X$.
The function $R_{X,p}$ is the rate--distortion function of $X$ for the distortion
$|x-y|^p$~\cite{CoverThomas2006}.
If $X$ has law $P$, we also write $R_{P,p}$ for $R_{X,p}$.
Put
\begin{equation}\label{eq:Cp-def-intro}
  C_p(D):=\sup_{\E|X|^p\le1}R_{X,p}(D).
\end{equation}
We call $C_p$ the \emph{covering profile}.

\begin{theorem}\label{thm:profile-intro}
Let $1\le p<\infty$.
For every fixed $0<\gamma<1$,
\begin{equation}\label{eq:profile-intro}
  \lim_{n\to\infty}\frac1n\log N(B_p^n,\gamma B_p^n)
  =C_p(\gamma^p).
\end{equation}
The function $C_p$ is finite and continuous on $(0,\infty)$ and strictly decreasing on
$(0,1)$.
Moreover, $C_p(1)=0$ and $C_p(D)\to\infty$ as $D\downarrow0$.
Hence, for every $R>0$, there is a unique $D_p(R)\in(0,1)$ such that
\begin{equation}\label{eq:Dp-intro}
  C_p(D_p(R))=R.
\end{equation}
If $(m_n)$ is a sequence of positive integers such that $n^{-1}\log m_n\to R>0$, then
\begin{equation}\label{eq:center-intro}
  \Gamma_{m_n}(B_p^n)\longrightarrow D_p(R)^{1/p}.
\end{equation}
\end{theorem}

We now characterize the $\ell_p$ balls for which the volume bound is asymptotically sharp
when $m=2^n$.

\begin{theorem}\label{thm:phase-intro}
For every fixed $p\in[1,\infty]$, the limit
\begin{displaymath}
  \gamma_p:=\lim_{n\to\infty}\Gamma_{2^n}(B_p^n)
\end{displaymath}
exists and
\begin{equation}\label{eq:phase-intro}
  \gamma_p=\frac12\quad\Longleftrightarrow\quad p\in\{1,2,\infty\}.
\end{equation}
In particular, $\gamma_p>1/2$ for $1<p<\infty$ with $p\ne2$.
\end{theorem}

The three cases of equality correspond to the cross-polytope, the Euclidean ball, and the
cube.

Let $B_X$ and $B_Y$ denote the closed unit balls of the normed spaces $X$ and $Y$,
respectively.
For a bounded operator $T\colon X\to Y$ and $k\in\mathbb{N}$, the $k$th dyadic
entropy number of $T$ is
\begin{displaymath}
  e_k(T):=\inf\left\{\varepsilon>0\;\middle\vert\;
    T(B_X)\subseteq\bigcup_{j=1}^{2^{k-1}}(y_j+\varepsilon B_Y)
    \text{ for some }y_1,\ldots,y_{2^{k-1}}\in Y\right\}.
\end{displaymath}
For the identity $I_{p,n}\colon\ell_p^n\to\ell_p^n$ we have
$e_k(I_{p,n})=\Gamma_{2^{k-1}}(B_p^n)$.
Thus Theorem~\ref{thm:profile-intro} has the following consequence.

\begin{corollary}\label{cor:entropy-intro}
Let $1\le p<\infty$ and let $(k_n)$ be a sequence of positive integers such that
$k_n/n\to\rho\in(0,\infty)$.
Then
\begin{equation}\label{eq:entropy-intro}
  e_{k_n}(I_{p,n})\longrightarrow D_p(\rho\log2)^{1/p}.
\end{equation}
\end{corollary}

The estimates $e_k(I_{p,n})\asymp2^{-(k-1)/n}$ in~\cite{Schuett1984,KV2020} hold with
constants independent of the dimension.
Corollary~\ref{cor:entropy-intro} determines the limit when $k_n/n$ tends to a positive
finite number.

By \eqref{eq:volume-intro} and Theorem~\ref{thm:profile-intro},
\begin{equation}\label{eq:slb-intro}
  C_p(D)\ge\frac1p\log\frac1D,\quad\forall D\in(0,1).
\end{equation}
For $p=1$ and $p=2$, equality holds in \eqref{eq:slb-intro} for every $D\in(0,1)$.
If $1<p<2$ or if $p>2$ is not an even integer, then $C_p(\gamma^p)>\log(1/\gamma)$ for
every $0<\gamma<1$.
For even integers $p=r\ge4$ we prove the same strict inequality for $0<\gamma<1$
satisfying $\gamma^{-r/(r-1)}\notin\mathbb{N}$.
Thus the strict inequality holds at $\gamma=1/2$ in both cases.
Theorem~\ref{thm:phase-intro} then follows from \eqref{eq:center-intro} for finite $p$
and from a tiling for $p=\infty$.

For the lower estimate in \eqref{eq:profile-intro} we bound the information that the
index of a covering ball conveys about a vector of independent observations.
For the upper estimate we round the coordinates to a grid of $O(\sqrt n)$ points for a
fixed approximation error.
We then cover the rounded vectors separately for each empirical distribution.

To see how strictness in \eqref{eq:slb-intro} is related to the zeros of a Fourier
transform, let $1<p<\infty$ and $D=\gamma^p$ with $0<\gamma<1$.
Let $G_p$ have the generalized Gaussian density \eqref{eq:gp-density}.
If equality holds in \eqref{eq:slb-intro}, then \eqref{eq:SLB} gives
$R_{G_p,p}(D)=p^{-1}\log(1/D)$.
By Lemma~\ref{lem:backward}, there exist independent random variables $Y$ and $G_p'$ such
that $G_p'\stackrel{d}{=}G_p$ and $G_p\stackrel{d}{=}Y+\gamma G_p'$, where
$\stackrel{d}{=}$ denotes equality in distribution.
For $1<p<2$ we consider the complex zeros of the Fourier transform of the density, and
for $p>2$ we use its real zeros.
In the case of even integers $p\ge4$, the leading oscillatory term determines the
restriction on $\gamma$ in Proposition~\ref{prop:gt2-even}.

For the relation between metric entropy and rate--distortion theory,
see~\cite{Donoho2000,KawabataDembo1994}, and for worst sources and related questions,
see~\cite{Sakrison1975,PolyanskiyWu2025}.
For precise asymptotics of the metric entropy of ellipsoids in Banach spaces, see Allard
and B\"olcskei~\cite{AllardBolcskei2026}.

\section{The covering profile}\label{sec:profile}

Fix $1\le p<\infty$ and let $G_p$ have the centered generalized Gaussian density
\begin{equation}\label{eq:gp-density}
  g_p(x)=\frac{p^{1-1/p}}{2\Gamma(1/p)}
  \exp\left(-\frac{|x|^p}{p}\right).
\end{equation}
Here $\Gamma$ denotes Euler's gamma function.
If $U$ has density $f_U$, its differential entropy is
$h(U):=-\int_{\R} f_U(x)\log f_U(x)\,\mathrm{d}x$
whenever the integral is defined.
We put $0\log0=0$ and allow $h(U)=-\infty$.

By \eqref{eq:gp-density}, $\E|G_p|^p=1$.
Among all laws with $\E|X|^p\le1$, the law of $G_p$ uniquely maximizes differential entropy.
See~\cite[Theorem~1]{DytsoLossy2018} and the maximum entropy argument
in~\cite[Chap.~12]{CoverThomas2006}.
In the normalization of Dytso et al., the density is proportional to
$\exp(-|x|^p/(2\alpha^p))$, and the $p$th absolute moment is $2\alpha^p/p$.
Taking $\alpha^p=p/2$ gives \eqref{eq:gp-density}.
By scaling, for every $a>0$ and every absolutely continuous $U$ with
$(\E|U|^p)^{1/p}\le a$, we have
\begin{equation}\label{eq:maxent}
  h(U)\le h(aG_p)=h(G_p)+\log a.
\end{equation}

\begin{lemma}\label{lem:finite}
For every $D>0$,
\begin{displaymath}
  0\le C_p(D)\le\log(1+D^{-1/p}).
\end{displaymath}
Moreover, $C_p(D)=0$ for $D\ge1$.
\end{lemma}

\begin{proof}
Let $X$ satisfy $\E|X|^p\le1$ and let $Z=D^{1/p}G_p$ be independent of $X$.
For $Y=X+Z$ we have $\E|X-Y|^p=D$.
The density of $X+Z$ is bounded by the supremum of the density of $Z$.
Hence $h(X+Z)$ is bounded from below.
The finite $p$th absolute moment and \eqref{eq:maxent} give an upper bound.
By independence, $I(X;Y)=h(X+Z)-h(Z)$.
By Minkowski's inequality, $(\E|X+Z|^p)^{1/p}\le1+D^{1/p}$.
It follows from \eqref{eq:maxent} that
\begin{displaymath}
  I(X;Y)\le
  h((1+D^{1/p})G_p)-h(D^{1/p}G_p)
  =\log(1+D^{-1/p}).
\end{displaymath}
Since $R_{X,p}(D)\le I(X;Y)$, taking the supremum over the laws of $X$ gives the upper bound.
For $D\ge1$, the constant reproduction $Y=0$ gives zero rate.
\end{proof}

\begin{lemma}\label{lem:regularity}
The function $C_p$ is nonincreasing and convex on $(0,\infty)$, and hence continuous there.
\end{lemma}

\begin{proof}
For a fixed law of $X$, increasing $D$ enlarges the class of admissible joint laws.
Hence $R_{X,p}$ is nonincreasing.
A convex combination of two joint laws with the same first marginal has distortion equal
to the corresponding convex combination of their distortions.
The product of the marginals of the mixture is the same convex combination of the two
product measures.
Joint convexity of relative entropy now gives the convexity of $R_{X,p}$ on taking infima.
The supremum in \eqref{eq:Cp-def-intro} is therefore nonincreasing and convex.
By Lemma~\ref{lem:finite}, it is finite on $(0,\infty)$ and hence continuous there.
\end{proof}

\begin{proposition}\label{prop:finite-support}
For every $D>0$,
\begin{equation}\label{eq:finite-support}
  C_p(D)=
  \sup_{\substack{X\text{ finitely supported}\\\E|X|^p\le1}}
  R_{X,p}(D).
\end{equation}
\end{proposition}

\begin{proof}
Denote the right-hand side of \eqref{eq:finite-support} by $C_p^{\mathrm{fin}}(D)$.
It suffices to prove $C_p(D)\le C_p^{\mathrm{fin}}(D)$.
Fix a random variable $X$ with $\E|X|^p\le1$.
Choose finite-valued approximations $X_m=f_m(X)$ such that
\begin{displaymath}
  |X_m|\le|X|\quad\text{almost surely}
  \quad\text{and}\quad
  \varepsilon_m:=\bigl(\E|X-X_m|^p\bigr)^{1/p}\longrightarrow0.
\end{displaymath}
For instance, truncate $|X|$ at $m$, round down to a multiple of $1/m$, and restore the
sign of $X$.
Then $X_m\to X$ almost surely and $|X-X_m|^p\le |X|^p$, so dominated convergence applies.

Fix $D>0$.
Given a joint law of $(X_m,Y)$ with $\E|X_m-Y|^p\le D$, use the conditional law of $Y$
given $X_m$ to form the Markov chain $X\to X_m\to Y$.
Since $X_m$ is a function of $X$, the chain rule gives $I(X;Y)=I(X_m;Y)$.
Minkowski's inequality yields
\begin{displaymath}
  \bigl(\E|X-Y|^p\bigr)^{1/p}\le\varepsilon_m+D^{1/p}.
\end{displaymath}
Taking the infimum over the admissible joint laws gives
\begin{displaymath}
  R_{X,p}((D^{1/p}+\varepsilon_m)^p)
  \le R_{X_m,p}(D)\le C_p^{\mathrm{fin}}(D).
\end{displaymath}
By Lemma~\ref{lem:finite}, the function $R_{X,p}$ is finite on $(0,\infty)$.
It is convex and hence continuous there.
Letting $m\to\infty$ and then taking the supremum over the laws of $X$ proves the
assertion.
\end{proof}

\begin{lemma}\label{lem:slb-gap}
Let $D>0$ and let $Y$ be a reproduction coupled with $G_p$.
Put $E=G_p-Y$ and $d=\E|E|^p$.
If $d\le D$, then, in the extended real numbers,
\begin{equation}\label{eq:slb-gap}
  I(G_p;Y)-\frac1p\log\frac1D
  =D_{\mathrm{KL}}\!\left(P_{E,Y}\,\middle\|\,P_{D^{1/p}G_p}\otimes P_Y\right)
    +\frac1p\left(1-\frac dD\right).
\end{equation}
Consequently, equality $I(G_p;Y)=p^{-1}\log(1/D)$ under the constraint $d\le D$ requires
that $d=D$, that $E\stackrel{d}{=}D^{1/p}G_p$, and that $E$ be independent of $Y$.
\end{lemma}

\begin{proof}
Let $Q_D$ denote the law of $D^{1/p}G_p$ and $q_D$ its density.
Let $\widetilde Q$ be the image of $P_{G_p}\otimes P_Y$ under the bijection
$(x,y)\mapsto(x-y,y)$.
Invariance of relative entropy under this bijection gives
$I(G_p;Y)=D_{\mathrm{KL}}(P_{E,Y}\|\widetilde Q)$.
With respect to the product of Lebesgue measure and $P_Y$, the densities of
$\widetilde Q$ and $Q_D\otimes P_Y$ are $g_p(e+y)$ and $q_D(e)$, respectively.
Both densities are strictly positive, so the two reference measures are equivalent.
If $P_{E,Y}$ is not absolutely continuous with respect to these measures, both relative
entropies are infinite, and \eqref{eq:slb-gap} holds.
Otherwise, the logarithm of the ratio of the two densities is integrable with respect to
$P_{E,Y}$ since $\E|G_p|^p=1$ and $d\le D$.
Hence
\begin{align*}
  D_{\mathrm{KL}}(P_{E,Y}\|Q_D\otimes P_Y)
  &=I(G_p;Y)+\E\log\frac{g_p(G_p)}{q_D(E)}\\
  &=I(G_p;Y)+\frac1p\left(\log D-1+\frac dD\right),
\end{align*}
where the second equality follows from \eqref{eq:gp-density}.
Rearranging gives \eqref{eq:slb-gap} even when the relative entropies are infinite.
For $d\le D$, both terms on the right-hand side of \eqref{eq:slb-gap} are nonnegative.
Equality in the lower bound forces both terms to vanish.
Thus $d=D$ and $P_{E,Y}=Q_D\otimes P_Y$.
\end{proof}

\begin{proposition}\label{prop:SLB}
For $0<D<1$,
\begin{equation}\label{eq:SLB}
  C_p(D)\ge R_{G_p,p}(D)\ge\frac1p\log\frac1D.
\end{equation}
In particular, $C_p(D)>0$ on $(0,1)$ and $C_p(D)\to\infty$ as $D\downarrow0$.
\end{proposition}

\begin{proof}
The first inequality follows from the definition of $C_p$ and the normalization of $G_p$.
The second follows from Lemma~\ref{lem:slb-gap}.
\end{proof}

\begin{proposition}\label{prop:strict-monotone}
The function $C_p$ is strictly decreasing on $(0,1)$.
\end{proposition}

\begin{proof}
By Lemma~\ref{lem:finite} and Proposition~\ref{prop:SLB}, $C_p(1)=0$ and $C_p(D)>0$ for
$0<D<1$.
For $0<D_1<D_2<1$ put $\lambda=(1-D_2)/(1-D_1)$.
Then $0<\lambda<1$ and
\begin{displaymath}
  D_2=\lambda D_1+(1-\lambda)\cdot1.
\end{displaymath}
By convexity, $C_p(D_2)\le\lambda C_p(D_1)<C_p(D_1)$.
\end{proof}

\section{The lower estimate}\label{sec:lower}

Throughout this section and the next let $1\le p<\infty$.
On $\R^n$ we consider the ball
\begin{displaymath}
  K_{n,p}=n^{1/p}B_p^n
  =\left\{x\in\R^n\;\middle\vert\;\frac1n\sum_{i=1}^n|x_i|^p\le1\right\}
\end{displaymath}
and the metric
\begin{displaymath}
  d_{n,p}(x,y)=\left(\frac1n\sum_{i=1}^n|x_i-y_i|^p\right)^{1/p}.
\end{displaymath}
Denote by $N(K_{n,p},d_{n,p},\gamma)$ the least number of closed balls of radius $\gamma$
in this metric, with centers in $\R^n$, covering $K_{n,p}$.
The map $x\mapsto n^{1/p}x$ is an isometry from $\ell_p^n$ onto $(\R^n,d_{n,p})$.
Hence
\begin{equation}\label{eq:scale}
  N(B_p^n,\gamma B_p^n)=N(K_{n,p},d_{n,p},\gamma).
\end{equation}

We first bound the information conveyed by the index of a covering ball.

\begin{lemma}\label{lem:label-bound}
Let $X_1,\ldots,X_n$ be independent real random variables with common law $\mu$.
Let $J$ be a measurable function of $(X_1,\ldots,X_n)$ taking values in a finite set of
cardinality $M$ endowed with the discrete $\sigma$-algebra.
Then
\begin{displaymath}
  \sum_{i=1}^n I(X_i;J)\le\log M.
\end{displaymath}
\end{lemma}

\begin{proof}
Put $q_j=\Pr\{J=j\}$ and consider only indices $j$ with $q_j>0$.
For each $i$, let $\mu_{ij}$ be the conditional law of $X_i$ given $J=j$.
Since $q_j\mu_{ij}\le\mu$, the Radon--Nikodym derivative
$R_{ij}=\mathrm{d}\mu_{ij}/\mathrm{d}\mu$ satisfies $0\le R_{ij}\le1/q_j$ almost
everywhere with respect to $\mu$.
Moreover, $R_{ij}>0$ almost everywhere with respect to $\mu_{ij}$.
The function $u|\log u|$, extended by zero at the origin, is bounded on $[0,1/q_j]$.
Hence $\log R_{iJ}(X_i)$ is integrable, and the definition of mutual information gives
\begin{displaymath}
  I(X_i;J)=\sum_j q_j\int_{\R}\log R_{ij}\,\mathrm{d}\mu_{ij}
          =\E\log R_{iJ}(X_i).
\end{displaymath}
Bounding the product for the selected index $J$ by the sum over all $j$ and using
independence for each fixed $j$, we obtain
\begin{displaymath}
  \E\prod_{i=1}^n R_{iJ}(X_i)
  \le\sum_j\E\prod_{i=1}^n R_{ij}(X_i)
  =\sum_j\prod_{i=1}^n\int_{\R}R_{ij}\,\mathrm{d}\mu\le M.
\end{displaymath}
Jensen's inequality for the logarithm now gives
\begin{displaymath}
  \sum_{i=1}^n I(X_i;J)
  =\E\log\prod_{i=1}^n R_{iJ}(X_i)
  \le\log M.
  \qedhere
\end{displaymath}
\end{proof}

\begin{lemma}\label{lem:sample-bound}
Let $X$ be a real random variable with $\E|X|^p\le1$.
For every $0<\gamma<1$ and every $D>\gamma^p$, there exists $n_0=n_0(P_X,p,\gamma,D)$ such
that, for all $n\ge n_0$, every covering of $B_p^n$ by $m$ translates of $\gamma B_p^n$
satisfies
\begin{displaymath}
  nR_{X,p}(D)\le\log(m+1).
\end{displaymath}
\end{lemma}

\begin{proof}
Choose $b>1$ such that $b\gamma^p<D$.
Let $X_1,X_2,\ldots$ be independent copies of $X$.
Put
\begin{displaymath}
  X^n=(X_1,\ldots,X_n)
  \quad\text{and}\quad
  A_n=\frac1n\sum_{i=1}^n|X_i|^p.
\end{displaymath}
By the strong law of large numbers, $A_n\to\E|X|^p<b$ almost surely.
The variables $A_n\mathbf{1}_{\{A_n\le b\}}$ have the same almost sure limit and are
bounded by $b$.
Since $\E A_n=\E|X|^p$, dominated convergence yields
\begin{equation}\label{eq:sample-tail}
  \E[A_n\mathbf{1}_{\{A_n>b\}}]\longrightarrow0.
\end{equation}

Choose $n_0$ so that the expectation in \eqref{eq:sample-tail} is less than $D-b\gamma^p$
for every $n\ge n_0$.
Fix such an $n$ and any covering as in the lemma.
Apply the dilation in \eqref{eq:scale} and then dilate by $b^{1/p}$.
The resulting $m$ balls of $d_{n,p}$-radius $b^{1/p}\gamma$ cover $b^{1/p}K_{n,p}$.
On $\{A_n\le b\}$, let $Y^n$ be the center of the first ball containing $X^n$.
On $\{A_n>b\}$, put $Y^n=0$.
Since the balls are closed, this choice is measurable.
Let $J$ denote the index of the selected ball, with an extra index for the origin.
Writing $D_i=\E|X_i-Y_i|^p$, we obtain
\begin{displaymath}
  \frac1n\sum_{i=1}^n D_i
  \le b\gamma^p+\E[A_n\mathbf{1}_{\{A_n>b\}}]<D.
\end{displaymath}
Choose $t>0$ such that $n^{-1}\sum_i D_i+t\le D$.
Each $Y_i$ is a function of $J$.
By the monotonicity and convexity of $R_{X,p}$ on $(0,\infty)$, the data processing
inequality, and Lemma~\ref{lem:label-bound},
\begin{displaymath}
  nR_{X,p}(D)
  \le\sum_{i=1}^n R_{X,p}(D_i+t)
  \le\sum_{i=1}^n I(X_i;Y_i)
  \le\sum_{i=1}^n I(X_i;J)\le\log(m+1).
  \qedhere
\end{displaymath}
\end{proof}

\begin{proposition}\label{prop:lower}
For every $0<\gamma<1$,
\begin{displaymath}
  \liminf_{n\to\infty}\frac1n\log N(B_p^n,\gamma B_p^n)
  \ge C_p(\gamma^p).
\end{displaymath}
\end{proposition}

\begin{proof}
Fix $D>\gamma^p$ and a law of $X$ with $\E|X|^p\le1$.
Put $N_n=N(B_p^n,\gamma B_p^n)$.
Since $N_n+1\le2N_n$, Lemma~\ref{lem:sample-bound} gives
\begin{displaymath}
  \liminf_{n\to\infty}\frac1n\log N_n\ge R_{X,p}(D).
\end{displaymath}
Taking the supremum over the laws of $X$ gives the lower bound $C_p(D)$.
The assertion follows by letting $D\downarrow\gamma^p$ and applying
Lemma~\ref{lem:regularity}.
\end{proof}

\section{The upper estimate}\label{sec:upper}

We approximate the points of $K_{n,p}$ by words over a finite alphabet.
For each empirical distribution we shall choose a product measure and sample the centers
of the covering balls from this measure.

\begin{lemma}\label{lem:square-grid}
For each $\eta>0$ there is a finite set $A_n\subseteq[-n,n]$ of cardinality at most
$2(1+\lfloor\sqrt n/\eta\rfloor)$ such that for every $x\in K_{n,p}$ there is a
$z\in K_{n,p}\cap A_n^n$ with $d_{n,p}(x,z)\le2\eta$.
\end{lemma}

\begin{proof}
Take
\begin{displaymath}
  A_n=\left\{\pm(\eta j)^2\;\middle\vert\;
    j=0,\ldots,\lfloor\sqrt n/\eta\rfloor\right\}
\end{displaymath}
and put
\begin{displaymath}
  Q_\eta(u)=\operatorname{sgn}(u)
    \left(\eta\left\lfloor\frac{\sqrt{|u|}}{\eta}\right\rfloor\right)^2.
\end{displaymath}
We have $|Q_\eta(u)|\le|u|$, and the difference of two squares gives
\begin{displaymath}
  |u-Q_\eta(u)|\le2\eta\sqrt{|u|}\le\eta(1+|u|),\quad\forall u\in\R.
\end{displaymath}
Since $|x_i|\le n^{1/p}\le n$ for $x\in K_{n,p}$, the word $z=(Q_\eta(x_i))_{i=1}^n$
belongs to $K_{n,p}\cap A_n^n$.
Minkowski's inequality gives $d_{n,p}(x,z)\le\eta+\eta d_{n,p}(x,0)\le2\eta$.
\end{proof}

Let $A$ be a finite subset of $\R$.
The empirical distribution $P_z$ of a word $z\in A^n$ is given by
\begin{displaymath}
  P_z(u)=\frac1n\left|\left\{i\in\{1,\ldots,n\}\;\middle\vert\;
    z_i=u\right\}\right|,\quad\forall u\in A.
\end{displaymath}
The words in $A^n$ with a given empirical distribution $P$ form the \emph{type class}
$T_P$.
There are at most $(n+1)^{|A|}$ type classes, since each letter occurs between $0$ and $n$
times.
For the method of types, see~\cite{Csiszar1998}.

Let $P$ be a probability law on $A$ and let $B$ be a finite subset of $\R$.
A channel $W$ with reproduction alphabet $B$ assigns to each $u$ with $P(u)>0$ a
probability law $W_u$ on $B$.
Its output law is $Q=\sum_uP(u)W_u$.
Put
\begin{displaymath}
  I(P,W)=\sum_u P(u)\sum_{y\in B}W_u(y)\log\frac{W_u(y)}{Q(y)}.
\end{displaymath}
Here and below, the sum over $u$ runs over the support of $P$.
We take the summand to be zero whenever $W_u(y)=0$.
Thus $I(P,W)$ is the mutual information of the joint law with masses $P(u)W_u(y)$.

\begin{lemma}\label{lem:repro-grid}
Let $a$ and $\eta$ be positive numbers.
Let $P$ be a probability law on a finite subset of $[-n,n]$ with $\sum_u P(u)|u|^p\le1$.
There is a channel $W$ with a finite reproduction alphabet $B$ such that
\begin{displaymath}
  \sum_u P(u)\sum_{y\in B}W_u(y)|u-y|^p\le(a+\eta)^p
  \quad\text{and}\quad
  I(P,W)\le C_p(a^p)+\eta.
\end{displaymath}
\end{lemma}

\begin{proof}
By Lemma~\ref{lem:finite} and the definition of $R_{P,p}$, there is a pair $(X,Y)$ with
$P_X=P$, $\E|X-Y|^p\le a^p$, and $I(X;Y)\le R_{P,p}(a^p)+\eta$.
Projecting $Y$ onto $[-n,n]$ cannot increase its distance from $X$.
Choose a finite ordered subset $B$ of $[-n,n]$ such that each point of the interval is
within distance $\eta$ of $B$.
Let $V$ be the first point of $B$ within distance $\eta$ of the projection of $Y$.
Then $V$ is a measurable function of $Y$, and $|X-V|\le|X-Y|+\eta$.
Put $W_u=P_{V\mid X=u}$.
Minkowski's inequality gives the distortion bound, and the data processing inequality
gives $I(P,W)=I(X;V)\le I(X;Y)\le C_p(a^p)+\eta$.
\end{proof}

\begin{lemma}\label{lem:product-cover}
Let $P$ be the empirical distribution of a word in $A^n$ and let $W$ be a channel with
finite reproduction alphabet $B$ and output law $Q$.
Suppose that
\begin{displaymath}
  \sum_u P(u)\sum_{y\in B}W_u(y)|u-y|^p\le D_-<D_+.
\end{displaymath}
For every $s>0$ and every $z\in T_P$, we have
\begin{align*}
  &Q^{\otimes n}\left\{y\in B^n\;\middle\vert\;
    d_{n,p}(z,y)^p\le D_+\right\}\\
  &\qquad\ge
  e^{-nI(P,W)-s}
  \left(1-\frac{D_-}{D_+}-\frac{n((\log n)^2+4)}{s^2}\right).
\end{align*}
If the right-hand side is at least $r>0$ and $|T_P|e^{-mr}<1$, then $m$ balls of
$d_{n,p}$-radius $D_+^{1/p}$ with centers in $B^n$ cover $T_P$.
\end{lemma}

\begin{proof}
Fix $z\in T_P$ and let $Y_1,\ldots,Y_n$ be independent, with $Y_i$ of law $W_{z_i}$ for
each $i$.
Thus $Y^n=(Y_1,\ldots,Y_n)$ has law $W_z=\bigotimes_{i=1}^n W_{z_i}$.
Since $P(z_i)\ge1/n$, we have $W_{z_i}(y)\le nQ(y)$ for every $y\in B$.
The random variables
\begin{displaymath}
  L_i=\log\frac{W_{z_i}(Y_i)}{Q(Y_i)}
\end{displaymath}
are thus defined $W_z$-almost surely, and $\sum_i\E L_i=nI(P,W)$.
On $\{L_i\ge0\}$ we have $L_i\le\log n$.
For $0<u<1$, the inequality $v\le e^v$ applied to $v=-\frac12\log u$ gives
$u(\log u)^2\le4$.
Consequently,
\begin{displaymath}
  \E[L_i^2\mathbf{1}_{\{L_i<0\}}]
  =\sum_{\substack{y\in B\\0<W_{z_i}(y)<Q(y)}}
    Q(y)\frac{W_{z_i}(y)}{Q(y)}
       \left(\log\frac{W_{z_i}(y)}{Q(y)}\right)^2\le4.
\end{displaymath}
In particular, $\operatorname{Var}(L_i)\le(\log n)^2+4$.

Under $W_z$, Markov's inequality bounds the probability of $d_{n,p}(z,Y^n)^p>D_+$ by
$D_-/D_+$.
By independence and Chebyshev's inequality, the probability of $\sum_i L_i>nI(P,W)+s$ is at
most $n((\log n)^2+4)/s^2$.
For each $y$ in the support of $W_z$ outside these two events we have
\begin{displaymath}
  W_z(y)\le e^{nI(P,W)+s}Q^{\otimes n}(y).
\end{displaymath}
Summing over these points and using the two probability estimates gives the asserted
lower bound.

Choose $m$ centers independently according to $Q^{\otimes n}$.
By the union bound, the probability of missing at least one word in $T_P$ is at most
$|T_P|(1-r)^m\le |T_P|e^{-mr}$.
If the last expression is less than one, a choice of centers covering $T_P$ exists.
\end{proof}

\begin{proposition}\label{prop:upper}
For every $0<\gamma<1$,
\begin{displaymath}
  \limsup_{n\to\infty}\frac1n\log N(B_p^n,\gamma B_p^n)
  \le C_p(\gamma^p).
\end{displaymath}
\end{proposition}

\begin{proof}
Fix $0<\eta<\gamma/5$.
Put $a=\gamma-5\eta$ and $C=C_p(a^p)$.
We shall use the distortion bounds
\begin{displaymath}
  D_-=(a+\eta)^p
  \quad\text{and}\quad
  D_+=(\gamma-3\eta)^p.
\end{displaymath}
Let $A_n$ be as in Lemma~\ref{lem:square-grid}.
Since $n^{-1}\sum_i|z_i|^p$ depends only on $P_z$, every type class meeting
$K_{n,p}\cap A_n^n$ lies entirely in this set.
For each such class $T_P$, choose a channel $W$ as in Lemma~\ref{lem:repro-grid}.

Since $a+\eta=\gamma-4\eta<\gamma-3\eta$, we have $D_-<D_+$.
For $s=n\eta$ the factor in parentheses below tends to $1-D_-/D_+>0$ independently of $P$.
Once this factor is positive, Lemma~\ref{lem:product-cover} and the bound
$I(P,W)\le C+\eta$ show that a ball of radius $\gamma-3\eta$ with center chosen according
to $Q^{\otimes n}$ contains any fixed word of $T_P$ with probability at least
\begin{displaymath}
  e^{-n(C+2\eta)}
    \left(1-\frac{D_-}{D_+}-\frac{(\log n)^2+4}{n\eta^2}\right).
\end{displaymath}
Since $e^{-n\eta}\to0$, there exists $n_0=n_0(p,\gamma,\eta)$ such that this probability is
at least $r_n=e^{-n(C+3\eta)}$ for all $n\ge n_0$ and all the classes under consideration.

Put $m_n=\lceil e^{n(C+4\eta)}\rceil$.
Since $|T_P|\le |A_n|^n$ and $|A_n|=O_\eta(\sqrt n)$, for all sufficiently large $n$ we have
\begin{displaymath}
  |T_P|e^{-m_nr_n}
  \le\exp\left(n\log|A_n|-e^{n\eta}\right)<1.
\end{displaymath}
Thus $m_n$ balls suffice for each class.
By Lemma~\ref{lem:square-grid}, increasing their radii by $2\eta$ gives a covering of
$K_{n,p}$ by balls of radius $\gamma-\eta$.
There are at most $(n+1)^{|A_n|}$ classes.
By \eqref{eq:scale} we therefore obtain
\begin{displaymath}
  \frac1n\log N(B_p^n,\gamma B_p^n)
  \le C+4\eta+\frac{\log2+|A_n|\log(n+1)}{n}.
\end{displaymath}
For fixed $\eta$ the last term tends to zero.
Taking the upper limit and then letting $\eta\downarrow0$ gives the assertion by
Lemma~\ref{lem:regularity}.
\end{proof}

\begin{proof}[Proof of Theorem~\ref{thm:profile-intro}]
Propositions~\ref{prop:lower} and~\ref{prop:upper} give \eqref{eq:profile-intro}.
The properties of $C_p$ follow from Lemmas~\ref{lem:finite} and~\ref{lem:regularity} and
Propositions~\ref{prop:SLB} and~\ref{prop:strict-monotone}.
In particular, $\lim_{D\uparrow1}C_p(D)=C_p(1)=0$.
By the intermediate value theorem and strict monotonicity, for each $R>0$ there is a unique
$D_p(R)\in(0,1)$ satisfying \eqref{eq:Dp-intro}.

Suppose now that $n^{-1}\log m_n\to R>0$ and put $\gamma_*=D_p(R)^{1/p}$.
For $0<\gamma<\gamma_*$ we have $C_p(\gamma^p)>R$.
By \eqref{eq:profile-intro}, $N(B_p^n,\gamma B_p^n)>m_n$ for all sufficiently large $n$.
No smaller radius can then suffice, so $\Gamma_{m_n}(B_p^n)\ge\gamma$.
For $\gamma_*<\gamma<1$ we have $C_p(\gamma^p)<R$, whence $N(B_p^n,\gamma B_p^n)<m_n$ and
$\Gamma_{m_n}(B_p^n)\le\gamma$ for all sufficiently large $n$.
Letting $\gamma$ tend to $\gamma_*$ from either side proves \eqref{eq:center-intro}.
\end{proof}

\begin{proof}[Proof of Corollary~\ref{cor:entropy-intro}]
Put $m_n=2^{k_n-1}$.
Since $n^{-1}\log m_n\to\rho\log2$, \eqref{eq:center-intro} gives \eqref{eq:entropy-intro}.
\end{proof}

\section{The cases \texorpdfstring{$p=1$ and $p=2$}{p=1 and p=2}}\label{sec:anchors}

We prove equality in \eqref{eq:SLB} for $p=1$ and $p=2$.
In the first case we reduce the problem to a finite alphabet and in the second we use a
Gaussian channel.

\subsection{\texorpdfstring{The case $p=1$}{The case p=1}}

Let $X$ have law $P$ on a finite set $A=\{a_1,\ldots,a_K\}\subset\R$, where $a_1<\cdots<a_K$.
Put $a_P=\E|X|$.

\begin{lemma}\label{lem:p1-alphabet}
In the definition of $R_{X,1}(D)$, it suffices to consider reproductions with values in
$A$.
\end{lemma}

\begin{proof}
If $K=1$, take $Y=a_1$.
Suppose that $K\ge2$ and let $\widehat Y$ be the projection of a reproduction $Y$ onto
$[a_1,a_K]$.
Then $|X-\widehat Y|\le|X-Y|$.
Given $\widehat Y=y\in[a_i,a_{i+1}]$, choose $Z$ in $\{a_i,a_{i+1}\}$ with conditional
mean $y$, using only $y$ in this choice.
At an endpoint take $Z=y$.
For each $x\in A$ the function $z\mapsto|x-z|$ is affine on $[a_i,a_{i+1}]$, since no
point of $A$ lies in its interior.
Thus $\E(|x-Z|\mid\widehat Y=y)=|x-y|$ and consequently $\E|X-Z|\le\E|X-Y|$.
The data processing inequality gives $I(X;Z)\le I(X;Y)$.
\end{proof}

\begin{lemma}\label{lem:p1-rd}
If $0<D<a_P$, then
\begin{displaymath}
  R_{X,1}(D)\le\log\frac{a_P}{D}.
\end{displaymath}
If $D\ge a_P$, then $R_{X,1}(D)=0$.
\end{lemma}

\begin{proof}
If $D\ge a_P$, the constant reproduction $Y=0$ gives zero rate.
Suppose that $0<D<a_P$.
The construction in Lemma~\ref{lem:p1-alphabet} increases neither the distortion nor the
mutual information.
Thus we may restrict the constrained problem and the Lagrangian infima below to channels
from $A$ to $A$.
The constrained problem is a convex program on the polytope of row-stochastic matrices.
Mix the identity channel with a channel having strictly positive entries.
Since the identity channel has zero distortion, a sufficiently small positive weight
on the second channel keeps the distortion below $D$.
The mixture lies in the relative interior of the channel polytope even if $K=1$.
Thus Slater's condition holds, and strong Lagrange duality gives
\begin{equation}\label{eq:p1-dual}
  R_{X,1}(D)=\sup_{s\ge0}\{\Phi_P(s)-sD\},
\end{equation}
where
\begin{displaymath}
  \Phi_P(s)=\inf_{P_{Y\mid X}}\bigl(I(X;Y)+s\E|X-Y|\bigr).
\end{displaymath}
The infimum defining $\Phi_P(s)$ is taken over all channels from $A$ to $A$.
A constant reproduction gives $\Phi_P(0)=0$.

Fix $s>0$ and let $0<\lambda\le s$.
Denote by $L_\lambda$ the Laplace law with density $(\lambda/2)e^{-\lambda|y|}$ and put
\begin{displaymath}
  Q_{s,\lambda}=\frac{\lambda^2}{s^2}\delta_0
  +\left(1-\frac{\lambda^2}{s^2}\right)L_\lambda,
\end{displaymath}
where $\delta_0$ is the unit point mass at $0$.
For every $x\in\R$ we have
\begin{equation}\label{eq:kernel}
  \int_\R e^{-s|x-y|}\,Q_{s,\lambda}(\mathrm{d}y)
  =\frac\lambda s e^{-\lambda|x|}.
\end{equation}
For $x\ge0$ and $\lambda<s$, splitting the integral at $0$ and $x$ gives
\begin{displaymath}
  \int_\R e^{-s|x-y|}\,L_\lambda(\mathrm{d}y)
  =\frac{\lambda}{s^2-\lambda^2}
    (se^{-\lambda x}-\lambda e^{-sx}),
\end{displaymath}
and substitution gives \eqref{eq:kernel}.
For $x<0$ the identity follows by symmetry.
If $\lambda=s$, it follows directly from $Q_{s,\lambda}=\delta_0$.

For $x\in A$ define a channel with values in $\R$ by
\begin{displaymath}
  W_x(\mathrm{d}y)=
  \frac{e^{-s|x-y|}\,Q_{s,\lambda}(\mathrm{d}y)}
  {\int e^{-s|x-z|}\,Q_{s,\lambda}(\mathrm{d}z)}.
\end{displaymath}
Let $P_Y$ be the output law for the input law $P$.
By the chain rule for relative entropy,
\begin{displaymath}
  \E D_{\mathrm{KL}}(W_X\|Q_{s,\lambda})
  =I(X;Y)+D_{\mathrm{KL}}(P_Y\|Q_{s,\lambda}).
\end{displaymath}
Dropping the last term and using \eqref{eq:kernel}, we obtain
\begin{align*}
  I(X;Y)+s\E|X-Y|
  &\le-\E\log\int e^{-s|X-y|}\,Q_{s,\lambda}(\mathrm{d}y)\\
  &=\log\frac{s}{\lambda}+\lambda a_P.
\end{align*}
Applying the projection and rounding of Lemma~\ref{lem:p1-alphabet} to this channel, we
obtain
\begin{displaymath}
  \Phi_P(s)\le\log\frac{s}{\lambda}+\lambda a_P.
\end{displaymath}
For $s>0$ choose $\lambda=\min\{s,1/a_P\}$.
Together with $\Phi_P(0)=0$ this gives
\begin{displaymath}
  \Phi_P(s)-sD\le
  \begin{cases}
    s(a_P-D),&0\le s\le1/a_P,\\
    1+\log(sa_P)-sD,&s\ge1/a_P.
  \end{cases}
\end{displaymath}
The first expression is at most $1-D/a_P\le\log(a_P/D)$.
The second attains its maximum $\log(a_P/D)$ at $s=1/D$.
The assertion follows from \eqref{eq:p1-dual}.
\end{proof}

\begin{proposition}\label{prop:p1}
For $0<D<1$,
\begin{displaymath}
  C_1(D)=\log\frac1D.
\end{displaymath}
Consequently, for every $0<\gamma<1$,
\begin{displaymath}
  \lim_{n\to\infty}\frac1n\log N(B_1^n,\gamma B_1^n)
  =\log\frac1\gamma,
\end{displaymath}
and $\gamma_1=1/2$.
\end{proposition}

\begin{proof}
Let $X$ be finitely supported and satisfy $\E|X|\le1$.
If $D<\E|X|$, Lemma~\ref{lem:p1-rd} gives $R_{X,1}(D)\le\log(\E|X|/D)\le\log(1/D)$.
Otherwise $R_{X,1}(D)=0$.
Taking the supremum and applying Proposition~\ref{prop:finite-support}, we obtain
$C_1(D)\le\log(1/D)$.
The reverse inequality follows from Proposition~\ref{prop:SLB}.
The covering assertions now follow from Theorem~\ref{thm:profile-intro} and $D_1(\log2)=1/2$.
\end{proof}

A related covering estimate for Laplacian type classes was stated by
Zhong, Alajaji, and Campbell~\cite[Lemma~3]{ZAC2006}.

\subsection{\texorpdfstring{The case $p=2$}{The case p=2}}

The estimate of Rogers~\cite{Rogers1963} for Euclidean balls also gives the covering
exponent in the following proposition.
In Verger-Gaugry~\cite[Theorem~1.1(ii)]{VG2005}, take the radius of the larger ball to be
$1/(2\gamma)$.

\begin{proposition}\label{prop:p2}
For $0<D<1$,
\begin{displaymath}
  C_2(D)=\frac12\log\frac1D.
\end{displaymath}
Consequently, for every $0<\gamma<1$,
\begin{displaymath}
  \lim_{n\to\infty}\frac1n\log N(B_2^n,\gamma B_2^n)
  =\log\frac1\gamma,
\end{displaymath}
and $\gamma_2=1/2$.
\end{proposition}

\begin{proof}
Proposition~\ref{prop:SLB} gives the lower bound.
For the upper bound let $\E X^2\le1$.
Translating $X$ and its reproduction by the same constant preserves both the distortion
and the mutual information.
We may thus assume that $\E X=0$ and put $\sigma^2=\E X^2\le1$.
If $D\ge\sigma^2$, take $Y=0$.
For $0<D<\sigma^2$ put
\begin{displaymath}
  a=1-\frac{D}{\sigma^2}
  \quad\text{and}\quad
  v=Da.
\end{displaymath}
Let $Z$ be a centered Gaussian random variable of variance $v$, independent of $X$.
Putting $Y=aX+Z$, we obtain
\begin{displaymath}
  \E|X-Y|^2=(1-a)^2\sigma^2+v=D.
\end{displaymath}
Moreover, \eqref{eq:maxent} with $p=2$ gives
\begin{align*}
  I(X;Y)
  &=h(aX+Z)-h(Z)\\
  &\le \frac12\log\frac{a^2\sigma^2+v}{v}
  =\frac12\log\frac{\sigma^2}{D}
  \le\frac12\log\frac1D.
\end{align*}
Thus $R_{X,2}(D)\le\frac12\log(1/D)$ for every source with $\E X^2\le1$.
Taking the supremum gives the required upper bound on $C_2(D)$.
The covering assertions follow from Theorem~\ref{thm:profile-intro} and $D_2(\log2)=1/4$.
\end{proof}

\section{A factorization criterion}\label{sec:factorization}

We derive a necessary condition for equality in the Shannon lower
bound~\cite[Sec.~4.5]{Gibson2017}.
For generalized Gaussian sources and additive decompositions,
see~\cite{DytsoLossy2018,DytsoAnalytical2018}.

A random variable $X$ is \emph{self-decomposable} if for every $0<c<1$ there exist
independent random variables $Y_c$ and $X'$ such that $X'\stackrel{d}{=}X$ and
$X\stackrel{d}{=}Y_c+cX'$.
For equal exponents, the proof of Theorem~6 in~\cite[Appendix~K]{DytsoAnalytical2018} uses
the fact that self-decomposability implies infinite divisibility.
As in Definition~8 of that paper, self-decomposability requires a decomposition for every
$c\in(0,1)$.
Its failure therefore leaves open the possibility of a decomposition at a prescribed
scale, in particular at $c=1/2$.
Here the distortion $D$ fixes the scale $c=D^{1/p}$.

\begin{lemma}\label{lem:backward}
Let $p>1$, $0<D<1$, and $c=D^{1/p}$.
If
\begin{displaymath}
  R_{G_p,p}(D)=\frac1p\log\frac1D,
\end{displaymath}
then there exist independent random variables $Y$ and $G_p'$, with
$G_p'\stackrel{d}{=}G_p$, such that
\begin{equation}\label{eq:cdecomp}
  G_p\stackrel{d}{=}Y+cG_p'.
\end{equation}
Consequently, if \eqref{eq:cdecomp} fails, the inequality in \eqref{eq:slb-intro} is strict
at $D=c^p$.
\end{lemma}

\begin{proof}
Choose joint laws of $(G_p,Y_k)$ approaching the infimum in the definition of $R_{G_p,p}(D)$.
With $E_k=G_p-Y_k$ and $d_k=\E|E_k|^p$ we then have
\begin{displaymath}
  d_k\le D
  \quad\text{and}\quad
  I(G_p;Y_k)\longrightarrow \frac1p\log\frac1D.
\end{displaymath}
Both terms on the right-hand side of \eqref{eq:slb-gap} are nonnegative and their sum
tends to zero.
Thus
\begin{displaymath}
  d_k\longrightarrow D
  \quad\text{and}\quad
  D_{\mathrm{KL}}\!\left(P_{E_k,Y_k}\,\middle\|\,
  P_{D^{1/p}G_p}\otimes P_{Y_k}\right)\longrightarrow0.
\end{displaymath}
By Pinsker's inequality, the total variation distance between $P_{E_k,Y_k}$ and
$P_{D^{1/p}G_p}\otimes P_{Y_k}$ tends to zero.
Minkowski's inequality gives
\begin{displaymath}
  (\E|Y_k|^p)^{1/p}
  \le (\E|G_p|^p)^{1/p}+(\E|E_k|^p)^{1/p}
  \le 1+D^{1/p}.
\end{displaymath}
Hence the laws $P_{Y_k}$ are tight by Markov's inequality.
Passing to a subsequence, we may assume that they converge weakly to a probability law $P_Y$.
Since the first factor is fixed,
\begin{displaymath}
  P_{D^{1/p}G_p}\otimes P_{Y_k}
  \Longrightarrow P_{D^{1/p}G_p}\otimes P_Y,
\end{displaymath}
and the total variation estimate gives the same weak limit for $P_{E_k,Y_k}$.
For each $k$ the sum $E_k+Y_k$ has the law of $G_p$.
Applying the continuous mapping theorem to addition gives $P_{G_p}=P_{D^{1/p}G_p}*P_Y$,
where $*$ denotes convolution.
Taking independent random variables $Y$ and $G_p'$ with laws $P_Y$ and $P_{G_p}$,
respectively, gives \eqref{eq:cdecomp}.
\end{proof}

Multiplying both sides of \eqref{eq:cdecomp} by the same positive number leaves the scale
$c$ unchanged.
For the density proportional to $e^{-|x|^p}$ we shall use the cosine integral
\begin{equation}\label{eq:Fp}
  F_p(z):=\int_0^\infty e^{-x^p}\cos(zx)\,\mathrm{d}x.
\end{equation}
For $p>1$, the integral converges uniformly on each disk $|z|\le R$, since $e^{-x^p+R x}$
is integrable on the positive half-line for every $R>0$.
Hence $F_p$ is entire.

\section{The case \texorpdfstring{$1<p<2$}{1<p<2}}\label{sec:lt2}

Under \eqref{eq:cdecomp}, each zero of the characteristic function of $G_p$ gives rise to
a geometric progression of zeros on the same ray.
For $1<p<2$ we exclude such a progression by shifting two paths of integration in
opposite directions.
For background on zeros of Fourier integrals, see P\'olya~\cite{Polya1923} and
Dimitrov--Rusev~\cite[Sec.~3]{DimitrovRusev2011}.

\begin{lemma}\label{lem:entire-prop}
Assume \eqref{eq:cdecomp} for some $p>1$ and $0<c<1$.
Let $\phi_p(z):=\E e^{izG_p}$ be the entire characteristic function of $G_p$.
Then the characteristic function $\psi(t):=\E e^{itY}$ of $Y$ extends to an entire
function, and
\begin{equation}\label{eq:entire-factor}
  \phi_p(z)=\psi(z)\phi_p(cz),\quad\forall z\in\mathbb{C}.
\end{equation}
If $\phi_p(z_0)=0$ and $z_0\ne0$, then all the numbers
\begin{equation}\label{eq:complex-chain}
  z_0,c^{-1}z_0,c^{-2}z_0,\ldots
\end{equation}
are zeros of $\phi_p$ on the same ray.
\end{lemma}

\begin{proof}
Fix $z\in\mathbb{C}$.
By \eqref{eq:cdecomp}, the random variable $e^{iz(Y+cG_p')}$ is integrable.
By independence and Fubini's theorem, $e^{iz(Y+cv)}$ is integrable for $P_{G_p'}$-almost
every $v$.
Fixing one such $v$ and dividing by $e^{izcv}$ gives the integrability of $e^{izY}$.
In particular, $\E e^{u|Y|}\le\E e^{uY}+\E e^{-uY}<\infty$ for every $u>0$.
Hence $\psi(z)=\E e^{izY}$ is entire.
Independence gives \eqref{eq:entire-factor} for complex $z$.
Substituting $c^{-1}z_0$ in \eqref{eq:entire-factor} and iterating, we obtain
\eqref{eq:complex-chain}.
\end{proof}

\begin{lemma}\label{lem:fixed-ray}
Let $1<p<2$.
The function $F_p$ has a zero different from the origin.
For every $z\in\mathbb{C}\setminus\{0\}$, the ray $\left\{tz\;\middle\vert\;t>0\right\}$
contains only finitely many zeros of $F_p$.
\end{lemma}

\begin{proof}
Put
\begin{displaymath}
  H(w)=\int_0^\infty e^{-u^p/p+wu}\,\mathrm{d}u
  \quad\text{and}\quad S(w)=H(w)+H(-w).
\end{displaymath}
By \eqref{eq:gp-density} and \eqref{eq:Fp},
\begin{equation}\label{eq:ray-normalization}
  \phi_p(z)=g_p(0)S(iz)=2g_p(0)p^{1/p}F_p(p^{1/p}z).
\end{equation}
Since $S$ is even and $S(\overline w)=\overline{S(w)}$, it suffices to consider
$w=re^{i\alpha}$ with $0\le\alpha\le\pi/2$.
We fix $\alpha$ throughout the estimates as $r\to\infty$.
Write $a=\cos\alpha$ and $b=\sin\alpha$, and put
\begin{displaymath}
  q=\frac{p}{p-1},\quad R=r^{1/(p-1)},\quad\text{and}\quad T=r^q=R^p=rR.
\end{displaymath}
For $P_\pm(z)=\pm(a+ib)z-z^p/p$ we use the principal power, with $0^p=0$.
The substitution $u=Rt$ gives $H(\pm w)/R=\int_0^\infty e^{TP_\pm(t)}\,\mathrm{d}t$.

\smallskip
\noindent\emph{Translation of the half-lines.}
For $s\ge0$ define
\begin{displaymath}
  J_\pm(T,s)=\int_0^\infty e^{TP_\pm(t\pm is)}\,\mathrm{d}t.
\end{displaymath}
Put $A=-\cos(\pi p/2)/p$, $d=\sin(\pi p/2)/p$, and $\mu=b-ia$.
Both $A$ and $d$ are positive.
For $s>0$ translate the two half-lines of integration by $is$ and $-is$, respectively.
For fixed $T>0$ apply Cauchy's theorem to the corresponding rectangles with vertical
sides at $0$ and $N$.
The integrands are continuous up to the boundary and holomorphic in the interiors.
Since $N^{-p}(N+iy)^p\to1$ uniformly for $|y|\le s$ and $p>1$, the integrals over the
vertical sides at $N$ tend to zero.
The horizontal integrals converge absolutely.
On the vertical sides at the origin we have $P_\pm(\pm iy)=(A\mp id)y^p-\mu y$ for
$0\le y\le s$.
Taking account of the orientations, we obtain
\begin{equation}\label{eq:ray-shift}
  \begin{aligned}
    S(w)/R&=J_+(T,s)+J_-(T,s)+2E(T,s),\\
    \text{where}\quad E(T,s)&=\int_0^s e^{T(Ay^p-\mu y)}\sin(dTy^p)\,\mathrm{d}y.
  \end{aligned}
\end{equation}
For $s=0$ this identity follows directly from the substitution $u=Rt$.

Write $V_\pm(t,s)=\Re P_\pm(t\pm is)$.
For $t\ge0$,
\begin{displaymath}
  V_\pm(t,s)=\pm at-bs-\frac1p\Re(t+is)^p.
\end{displaymath}
For fixed $s$, both functions are strictly concave on $[0,\infty)$.
Indeed, for $t>0$ their common second derivative is $-(p-1)\Re(t+is)^{p-2}$.
It is negative since $|p-2|<1$ and $|\arg(t+is)|\le\pi/2$.
Moreover, $V_\pm(t,s)\sim-t^p/p$ as $t\to\infty$.
Thus, if $V_\pm(t,s)\le u$ on a measurable set $D\subset[0,\infty)$, then for $T\ge1$ we
have
\begin{equation}\label{eq:ray-far}
  \int_D e^{TV_\pm(t,s)}\,\mathrm{d}t
  \le e^{(T-1)u}\int_0^\infty e^{V_\pm(t,s)}\,\mathrm{d}t.
\end{equation}

\smallskip
\noindent\emph{The directions $0\le\alpha\le\alpha_*$.}
Put $\omega_*=\pi/(2p)$ and $\alpha_*=(p-1)\omega_*=\pi/(2q)$.
Suppose first that $0\le\alpha\le\alpha_*$.
Put $\omega=\alpha/(p-1)$, $h=\cos\omega$, $s=\sin\omega$, and $z_0=h+is$.
Then $h>0$, $z_0^{p-1}=a+ib$, and $P_+'(z_0)=0$.
By strict concavity, $V_+(\cdot,s)$ attains its maximum only at $h$, and
\begin{displaymath}
  m=V_+(h,s)=(1-1/p)\cos(p\omega)\ge0.
\end{displaymath}
Since $a>0$, we have $V_-(t,s)<m$ for $t>0$, and $V_-(0,s)=V_+(0,s)<m$.
Continuity and the limit at infinity give $\sup_{t\ge0}V_-(t,s)<m$.
By \eqref{eq:ray-far}, $J_-(T,s)=o(e^{Tm}/\sqrt T)$.

With $B=(p-1)z_0^{p-2}/2$ we have $\Re B>0$ and, near $h$,
\begin{displaymath}
  P_+(t+is)=P_+(z_0)-B(t-h)^2+O(|t-h|^3).
\end{displaymath}
Choose $0<\eta<h$ so that $V_+(t,s)-m\le-(\Re B)(t-h)^2/2$ whenever $|t-h|<\eta$.
On the complement of this interval in $[0,\infty)$, the supremum of $V_+(\cdot,s)$ is
strictly less than $m$, so \eqref{eq:ray-far} applies with $u<m$.
For $|t-h|<\eta$ put $v=\sqrt T(t-h)$.
After division by $e^{TP_+(z_0)}$ the exponential factor tends to $e^{-Bv^2}$ for each
fixed $v$.
Extended by zero outside $|v|<\eta\sqrt T$, it is bounded in modulus by $e^{-(\Re B)v^2/2}$.
Dominated convergence therefore gives
\begin{equation}\label{eq:ray-local}
  \sqrt T e^{-TP_+(z_0)}J_+(T,s)
  \longrightarrow \int_{\R}e^{-Bv^2}\,\mathrm{d}v
  =\sqrt{\pi/B}\ne0,
\end{equation}
where the square root has positive real part.

It remains to estimate $E(T,s)$.
If $\alpha<\alpha_*$, then $m>0$.
At the endpoints of $[0,s]$ the convex function $y\mapsto Ay^p-by$ takes the values $0$
and $V_+(0,s)$, both strictly less than $m$.
Hence $E(T,s)=o(e^{Tm}/\sqrt T)$.

In the critical direction $\alpha=\alpha_*$, we have $m=0$ and $s=s_*:=\sin\omega_*>0$.
The strict inequality $V_+(0,s_*)<0$ gives
\begin{equation}\label{eq:ray-edge}
  \kappa_*:=\sin\alpha_*-A s_*^{p-1}>0.
\end{equation}
Hence $Ay^p-by\le-\kappa_*y$ for $0\le y\le s_*$, and
$|E(T,s_*)|\le1/(T\kappa_*)=o(T^{-1/2})$.
It follows from \eqref{eq:ray-shift} and \eqref{eq:ray-local} that for each fixed
$\alpha\in[0,\alpha_*]$ there is an $r_0=r_0(p,\alpha)$ such that $S(re^{i\alpha})\ne0$
for every $r\ge r_0$.

\smallskip
\noindent\emph{The directions $\alpha_*<\alpha\le\pi/2$.}
Keep the height $s=s_*$ and put $\delta=(\sin\alpha-\sin\alpha_*)s_*>0$.
As $\alpha$ increases from $\alpha_*$ to the given angle, the coefficient of $t$ in
$V_+(t,s_*)$ decreases and the constant term decreases by $\delta$.
Since the maximum in the critical direction is zero, we have
$V_-(t,s_*)\le V_+(t,s_*)\le-\delta$ for every $t\ge0$.
By \eqref{eq:ray-far}, both horizontal integrals are $o(T^{-p})$.

In $E(T,s_*)$ put $v=Ty$.
With $\operatorname{sinc} x=\sin x/x$ for $x\ne0$ and $\operatorname{sinc}0=1$, we obtain
\begin{displaymath}
  T^pE(T,s_*)=d\int_0^{Ts_*} v^p e^{AT^{1-p}v^p-\mu v}
    \operatorname{sinc}(dT^{1-p}v^p)\,\mathrm{d}v.
\end{displaymath}
On the interval of integration we have $T^{1-p}v^p\le s_*^{p-1}v$.
By \eqref{eq:ray-edge}, $\Re\mu-A s_*^{p-1}\ge\kappa_*$.
The integrand, extended by zero to the rest of the positive half-line, is therefore bounded
in modulus by $v^p e^{-\kappa_*v}$.
Dominated convergence yields
\begin{displaymath}
  \lim_{T\to\infty}T^p E(T,s_*)
  =d\int_0^\infty v^p e^{-\mu v}\,\mathrm{d}v
  =d\,\Gamma(p+1)(\mu^{-1})^{p+1}\ne0.
\end{displaymath}
For positive real $\mu$, the last equality follows by substitution.
It extends to $\Re\mu>0$ by analytic continuation, since on each compact subset of this
half-plane the integrand is bounded in modulus by $v^p e^{-\sigma v}$ for some $\sigma>0$.

Since $RT^{-p}=r^{-p-1}$, \eqref{eq:ray-shift} shows that $r^{p+1}S(re^{i\alpha})$ has a
nonzero limit.
Thus for each fixed direction in either range the zeros on the ray lie in a bounded segment.
By \eqref{eq:ray-normalization} the same holds for $F_p$.
The zeros of $F_p$ on this segment are finite in number since $F_p$ is entire and $F_p(0)>0$.

\smallskip
\noindent\emph{Existence of a zero.}
For $\alpha=\pi/2$ we have $\mu=1$.
Using \eqref{eq:ray-normalization} in the preceding limit, we obtain
\begin{equation}\label{eq:ray-real}
  \lim_{r\to\infty} r^{p+1}\phi_p(r)=2g_p(0)d\,\Gamma(p+1)>0.
\end{equation}
Suppose that $\phi_p$ has no zeros.
Let $L$ be the primitive of $\phi_p'/\phi_p$ with $L(0)=0$.
Since $\phi_p(0)=1$, we have $\phi_p=e^L$.
Young's inequality gives
\begin{displaymath}
  (|z|+1)|x|\le |x|^p/p+(|z|+1)^q/q.
\end{displaymath}
It follows from \eqref{eq:gp-density} that
$|e^{izx}|g_p(x)\le g_p(0)e^{-|x|}\exp((|z|+1)^q/q)$.
Integrating with respect to $x$ gives $\Re L(z)=\log|\phi_p(z)|\le C\rho^q$ for
$|z|\le2\rho$ and $\rho\ge1$, where $C>0$ depends only on $p$.

Put $M=C\rho^q$.
The function $L/(2M-L)$ vanishes at the origin and has modulus at most one on $|z|<2\rho$.
By Schwarz's lemma, its modulus is at most $1/2$ for $|z|\le\rho$.
Hence $|L(z)|\le2M$ on the smaller disk.
Letting $\rho\to\infty$ in Cauchy's estimates, we see that every Taylor coefficient of
degree greater than $q$ vanishes.
Thus $L$ is a polynomial.
On the other hand, \eqref{eq:ray-real} gives
\begin{displaymath}
  \Re L(2r)-\Re L(r)\longrightarrow -(p+1)\log 2.
\end{displaymath}
The polynomial $r\mapsto\Re L(2r)-\Re L(r)$ vanishes at zero and cannot have a finite
nonzero limit at infinity.
This contradiction proves that $\phi_p$ has a zero.
By \eqref{eq:ray-normalization} so does $F_p$.
\end{proof}

\begin{theorem}\label{thm:lt2-factor}
Let $1<p<2$.
For every $c\in(0,1)$, there are no independent random variables $Y$ and $G_p'$ with
$G_p'\stackrel{d}{=}G_p$ such that
\begin{displaymath}
  G_p\stackrel{d}{=}Y+cG_p'.
\end{displaymath}
Consequently, for every $0<D<1$,
\begin{equation}\label{eq:lt2-strict-rd}
  R_{G_p,p}(D)>\frac1p\log\frac1D,
\end{equation}
and for every $0<\gamma<1$,
\begin{equation}\label{eq:lt2-strict-cover}
  C_p(\gamma^p)>\log\frac1\gamma.
\end{equation}
\end{theorem}

\begin{proof}
By Lemma~\ref{lem:fixed-ray} and \eqref{eq:ray-normalization}, $\phi_p$ has a zero
$z_0\ne0$ and only finitely many zeros on the ray through $z_0$.
If \eqref{eq:cdecomp} held, Lemma~\ref{lem:entire-prop} would give the infinitely many
distinct zeros in \eqref{eq:complex-chain} on this ray, a contradiction.
For $0<D<1$, take $c=D^{1/p}$ in Lemma~\ref{lem:backward} to obtain
\eqref{eq:lt2-strict-rd}.
Since the $p$th absolute moment of $G_p$ is one, the definition of $C_p$ at $D=\gamma^p$
gives \eqref{eq:lt2-strict-cover}.
\end{proof}

\section{The case \texorpdfstring{$p>2$}{p>2}}\label{sec:gt2}

Let $2<p<\infty$.
We shall use only the real zeros of $\phi_p$.
Since the density $g_p$ in \eqref{eq:gp-density} is even, we have
\begin{equation}\label{eq:density-gt2}
  \phi_p(x)=2g_p(0)\Re\int_0^\infty e^{-u^p/p+ixu}\,\mathrm{d}u,\quad\forall x\in\R.
\end{equation}
In particular, $\phi_p$ is real on $\R$.
If \eqref{eq:cdecomp} holds for some $0<c<1$, independence gives
\begin{equation}\label{eq:factor-real}
  \phi_p(x)=\E e^{ixY}\phi_p(cx),\quad\forall x\in\R.
\end{equation}
Thus, for each positive zero $z$ of $\phi_p$, all the numbers
\begin{equation}\label{eq:real-chain}
  z,\ c^{-1}z,\ c^{-2}z,\ldots
\end{equation}
are zeros of $\phi_p$.

For the next lemma see Dytso et al.~\cite[Theorem~3]{DytsoAnalytical2018}.
A positive dilation of the random variable rescales the zeros.
We include a proof for the normalization in \eqref{eq:density-gt2}.

\begin{lemma}\label{lem:real-zero}
For every $p>2$, $\phi_p$ has a positive real zero.
\end{lemma}

\begin{proof}
Suppose that $\phi_p$ has no positive real zero.
Since $\phi_p$ is even and continuous with $\phi_p(0)=1$, we then have $\phi_p(x)>0$ for
every $x\in\R$.
For $\varepsilon>0$, put
\begin{displaymath}
  g_{p,\varepsilon}(t)=\frac{1}{2\pi}
    \int_{\R}e^{-\varepsilon x^2}\phi_p(x)\cos(tx)\,\mathrm{d}x.
\end{displaymath}
By Fubini's theorem and the Fourier transform of a Gaussian, $g_{p,\varepsilon}$ is the
convolution of $g_p$ with the centered Gaussian density of variance $2\varepsilon$.
Since $g_p$ is bounded and continuous, $g_{p,\varepsilon}(t)\to g_p(t)$ as
$\varepsilon\downarrow0$ for every $t\in\R$.
Integrating $1-\cos(2tx)\le4(1-\cos(tx))$ against the nonnegative weight
$e^{-\varepsilon x^2}\phi_p(x)/(2\pi)$ and letting $\varepsilon\downarrow0$, we obtain
\begin{displaymath}
  g_p(0)-g_p(2t)\le4\bigl(g_p(0)-g_p(t)\bigr).
\end{displaymath}
For $t>0$ we have $g_p(0)-g_p(t)>0$.
Dividing by this difference and letting $t\downarrow0$ gives
\begin{displaymath}
  2^p=\lim_{t\downarrow0}\frac{1-e^{-2^pt^p/p}}{1-e^{-t^p/p}}\le4,
\end{displaymath}
contrary to $p>2$.
\end{proof}

We shall use the same translation of the path of integration in both cases below.
For $d>0$ and $x\ge0$ put $K(z)=\exp(-dz^p+ixz)$, where we take the principal power in
the first quadrant and set $0^p=0$.
For every $s>0$, we have
\begin{equation}\label{eq:shift-gt2}
  \int_0^\infty K(t)\,\mathrm{d}t
  =\int_0^\infty K(t+is)\,\mathrm{d}t+i\int_0^s K(iy)\,\mathrm{d}y.
\end{equation}
Indeed, $K$ is continuous on the closed rectangle with vertices $0,R,R+is,is$ and
holomorphic in its interior.
As $R\to\infty$, $R^{-p}(R+iy)^p=(1+iy/R)^p\to1$ uniformly for $0\le y\le s$.
Thus there exists $R_0=R_0(p,s)$ such that $\Re((R+iy)^p)\ge R^p/2$ whenever $R\ge R_0$ and
$0\le y\le s$.
The bound $|K(R+iy)|\le e^{-dR^p/2}$ proves absolute convergence on the upper horizontal
ray and shows that the integral over the right side tends to zero.
Cauchy's theorem gives \eqref{eq:shift-gt2}.

\subsection{Exponents that are not even integers}

If $p>2$ is not an even integer, the eventual sign of $\phi_p$ on the positive real axis
also follows from the heat kernel expansion of Barvinsky, Pronin, and
Wachowski~\cite[(1.3) and (3.4)]{BPW2019}.
In their notation, take $d=1$, $\nu=p/2$, and $\tau=1/p$.
Since $\Gamma(-p/2)$ is finite, the leading term is a nonzero multiple of $x^{-p-1}$.
We give a direct proof of the sign estimate.

\begin{proposition}\label{prop:gt2-noneven}
Suppose that $p>2$ is not an even integer.
Then \eqref{eq:cdecomp} fails for every $c\in(0,1)$.
Consequently, for every $0<\gamma<1$,
\begin{displaymath}
  C_p(\gamma^p)>\log(1/\gamma).
\end{displaymath}
\end{proposition}

\begin{proof}
Take $s=1$ and $d=1/p$ in \eqref{eq:shift-gt2}.
The modulus of the first integral on the right is at most $A e^{-x}$, where
\begin{displaymath}
  A=\int_0^\infty\exp\left(-\frac{\Re((t+i)^p)}{p}\right)\,\mathrm{d}t<\infty.
\end{displaymath}
Put $\sigma=\sin(\pi p/2)$ and $\rho=\cos(\pi p/2)$.
The real part of the second term on the right of \eqref{eq:shift-gt2} is
\begin{displaymath}
  V(x)=\int_0^1 e^{-xy-\rho y^p/p}\sin(\sigma y^p/p)\,\mathrm{d}y.
\end{displaymath}
Here $\sigma\ne0$ and $0<|\sigma|y^p/p<\pi$ for $0<y\le1$.
Hence the integrand has the sign of $\sigma$ throughout $(0,1]$.
Restricting the integral to $[0,1/2]$ gives $\sigma V(x)\ge B e^{-x/2}$, where
\begin{displaymath}
  B=\int_0^{1/2}e^{-\rho y^p/p}\sigma\sin(\sigma y^p/p)\,\mathrm{d}y>0.
\end{displaymath}
Combining the two estimates and using $|\sigma|\le1$, we obtain $\sigma\phi_p(x)>0$ for
$x\ge0$ as soon as $B e^{x/2}>A$.
By Lemma~\ref{lem:real-zero}, $\phi_p$ has a positive zero.
If \eqref{eq:cdecomp} held, the sequence in \eqref{eq:real-chain} would contain arbitrarily
large positive zeros, a contradiction.
The strict inequality follows from Lemma~\ref{lem:backward} with $c=\gamma$.
\end{proof}

\subsection{Even integer exponents}

For even integers $p\ge4$ we shall use the leading oscillatory term of the expansion on
the real axis.
For the full expansion see Paris~\cite[Sec.~4.1, (30)]{Paris2012} with $n=r$ and $\nu=1$
in the cosine integral.
We derive the required estimate by translating the half-line in \eqref{eq:density-gt2}.

\begin{lemma}\label{lem:even-zero-asympt}
Let $r\ge4$ be an even integer and put $q=r/(r-1)$.
There exist $a>0$, $b\in\R$, and a positive function $M$ on $(0,\infty)$ such that
\begin{equation}\label{eq:even-zero-asympt}
  \frac{\phi_r(x)}{M(x)}=\sin(ax^q+b)+o(1)
  \quad\text{as }x\to\infty.
\end{equation}
\end{lemma}

\begin{proof}
Put $\theta=\pi/(2(r-1))$, $h=\cos\theta$, and $s=\sin\theta$.
Let
\begin{displaymath}
  z_0=h+is
  \quad\text{and}\quad
  \Phi(z)=-\frac{z^r}{r}+iz.
\end{displaymath}
For $x>0$, put $\tau=x^q$.
The substitution $u=x^{1/(r-1)}t$ in \eqref{eq:density-gt2} gives an integral with exponent
$\tau\Phi(t)$.
Apply \eqref{eq:shift-gt2} with $p=r$, $d=\tau/r$, and frequency $\tau$.
Since $r$ is even, $\Phi(iy)$ is real for $y\in\R$.
Thus the integral along the vertical segment has zero real part.
It follows that
\begin{displaymath}
  \phi_r(x)=2g_r(0)x^{1/(r-1)}
    \Re\int_0^\infty e^{\tau\Phi(t+is)}\,\mathrm{d}t.
\end{displaymath}

We first show that $U(t)=\Re((t+is)^r)$ has a unique minimum on $[0,\infty)$ at $h$.
Since $z_0^{r-1}=i$, we have $U(h)=-s$.
Moreover, $U(0)\ge-s^r>-s$ and $U(t)\to\infty$ as $t\to\infty$.
At a minimum, $z=t+is$ therefore satisfies $\Re(z^{r-1})=0$.
If $t>h$, then $0<\arg z<\theta$ and $\Re(z^{r-1})>0$.
If $0<t<h$, then $|z|<1$, and at a stationary point we have
\begin{displaymath}
  U(t)=-s\Im(z^{r-1})\ge -s|z|^{r-1}>-s.
\end{displaymath}
Hence $h$ is the unique minimizer.

Since $\Phi'(z_0)=0$, there is a polynomial $B$ such that
\begin{displaymath}
  \Phi(t+is)=\Phi(z_0)-B(t)(t-h)^2
  \quad\text{and}\quad
  B(h)=\frac{r-1}{2}z_0^{r-2}=\frac{r-1}{2}(s+ih).
\end{displaymath}
For $t\ge0$ with $t\ne h$, we have $\Re B(t)=(U(t)+s)/(r(t-h)^2)>0$.
Moreover, $\Re B(h)>0$ and $\Re B(t)\to\infty$ as $t\to\infty$.
By continuity, there exists $\beta>0$ such that $\Re B(t)\ge\beta$ for all $t\ge0$.
With $v=\sqrt{\tau}(t-h)$, we obtain
\begin{displaymath}
  \sqrt{\tau}\,e^{-\tau\Phi(z_0)}
    \int_0^\infty e^{\tau\Phi(t+is)}\,\mathrm{d}t
  =\int_{-h\sqrt{\tau}}^\infty
     e^{-B(h+v/\sqrt{\tau})v^2}\,\mathrm{d}v.
\end{displaymath}
Extend the integrand on the right by zero to the rest of $\R$.
Its modulus is bounded by $e^{-\beta v^2}$.
By dominated convergence, the last integral tends to
\begin{displaymath}
  L=\int_{\R}e^{-B(h)v^2}\,\mathrm{d}v=\sqrt{\pi/B(h)}\ne0,
\end{displaymath}
where the square root has positive real part.
Since $\Phi(z_0)=(1-1/r)(-s+ih)$, put $a=(1-1/r)h$ and $b=\arg L+\pi/2$.
Take
\begin{displaymath}
  M(x)=2g_r(0)x^{1/(r-1)}\tau^{-1/2}e^{\tau\Re\Phi(z_0)}|L|.
\end{displaymath}
Taking real parts gives \eqref{eq:even-zero-asympt}, since multiplication of the error by
$e^{ia\tau}$ leaves its modulus unchanged.
\end{proof}

\begin{proposition}\label{prop:gt2-even}
Let $p=r\ge4$ be an even integer.
If $0<c<1$ satisfies
\begin{equation}\label{eq:scale-arith}
  c^{-r/(r-1)}\notin\mathbb{N},
\end{equation}
then \eqref{eq:cdecomp} fails.
In particular, it fails for $c=1/2$.
\end{proposition}

\begin{proof}
With the notation of Lemma~\ref{lem:even-zero-asympt}, put $\lambda=c^{-q}$.
In the phase variable $u=ax^q+b$, the dilation $x\mapsto c^{-1}x$ induces the affine map
\begin{equation}\label{eq:index-affine}
  T(u)=\lambda u+(1-\lambda)b.
\end{equation}
Suppose that \eqref{eq:cdecomp} holds.
By \eqref{eq:factor-real}, if $u$ is the phase of a positive zero of $\phi_r$, then $T(u)$
is also the phase of a positive zero.

By \eqref{eq:scale-arith}, $\delta_0:=|\sin(\lambda\pi)|>0$.
Choose $0<\delta<\min\{\pi/2,\delta_0/(4\lambda)\}$.
Then choose $x_0>0$ so that the error in \eqref{eq:even-zero-asympt} has modulus less
than $\min\{\sin\delta,\delta_0/4\}$ for every $x\ge x_0$.
Let $k$ be an integer with $k\pi-\delta\ge ax_0^q+b$.
Since $M$ is positive, the values of $\phi_r$ at the two points with phases $k\pi-\delta$
and $k\pi+\delta$ have opposite signs.
By continuity there is a zero $x_k\ge x_0$ with phase $u_k$ satisfying $|u_k-k\pi|\le\delta$.
The zero $c^{-1}x_k$ also lies in $[x_0,\infty)$.
Applying \eqref{eq:even-zero-asympt} at this zero gives $|\sin T(u_k)|<\delta_0/4$.

For two consecutive indices we have $|u_{k+1}-u_k-\pi|\le2\delta$.
Using $|\sin v-\sin w|\le|v-w|$, \eqref{eq:index-affine}, and the subtraction formula for
the sine, we obtain
\begin{displaymath}
  \begin{aligned}
    \delta_0
      &\le 2\lambda\delta+
        |\sin(T(u_{k+1})-T(u_k))|\\
      &\le 2\lambda\delta+|\sin T(u_{k+1})|+|\sin T(u_k)|<\delta_0,
  \end{aligned}
\end{displaymath}
a contradiction.
For $c=1/2$ we have $2<2^q\le2^{4/3}<3$, so \eqref{eq:scale-arith} holds.
\end{proof}

\begin{theorem}\label{thm:gt2}
For every finite $p>2$,
\begin{equation}\label{eq:gt2-rd}
  R_{G_p,p}(2^{-p})>\log2,
\end{equation}
and consequently
\begin{equation}\label{eq:gt2-C}
  C_p(2^{-p})>\log2.
\end{equation}
\end{theorem}

\begin{proof}
For $c=1/2$ the factorization \eqref{eq:cdecomp} is excluded by
Proposition~\ref{prop:gt2-noneven} if $p$ is not an even integer and by
Proposition~\ref{prop:gt2-even} otherwise.
Lemma~\ref{lem:backward} gives \eqref{eq:gt2-rd}, and the definition of $C_p$ gives
\eqref{eq:gt2-C}.
\end{proof}

\section{The case of \texorpdfstring{$2^n$}{2-to-the-n} translates}\label{sec:consequences}

\begin{proof}[Proof of Theorem~\ref{thm:phase-intro}]
For $1\le p<\infty$, Theorem~\ref{thm:profile-intro} with $m_n=2^n$ gives
$\gamma_p=D_p(\log2)^{1/p}$.
For $p=1$ and $p=2$, Propositions~\ref{prop:p1} and~\ref{prop:p2} give
$D_p(\log2)=2^{-p}$ and hence $\gamma_p=1/2$.

For $1<p<2$ we have $C_p(2^{-p})>\log2$ by Theorem~\ref{thm:lt2-factor}.
For $2<p<\infty$ the same inequality follows from Theorem~\ref{thm:gt2}.
Since $C_p$ is strictly decreasing on $(0,1)$ and $C_p(D_p(\log2))=\log2$, we obtain
$D_p(\log2)>2^{-p}$ and hence $\gamma_p>1/2$ in both cases.

Finally, the $2^n$ translates of $(1/2)B_\infty^n$ with centers in $\{-1/2,1/2\}^n$ cover
$B_\infty^n$ and have pairwise disjoint interiors.
Together with \eqref{eq:volume-intro} this gives $\Gamma_{2^n}(B_\infty^n)=1/2$ for every
$n$.
\end{proof}

\begin{remark}
For $1<p<\infty$ with $p\ne2$, the formula for $\gamma_p$ is implicit.
It would be of interest to estimate $\gamma_p-1/2$ as $p\to2^\pm$ and as $p\to\infty$.
\end{remark}

\begingroup
\small
\section*{Acknowledgements}

This work was supported by the Fundamental Research Program of Shanxi Province (grant
number 202403021221109).
\endgroup

\end{document}